\documentclass{article}
\usepackage{graphicx} 
\usepackage{amssymb}
\usepackage{amsmath}
\usepackage{amsthm}
\usepackage{bbm}
 \usepackage{bm}
\usepackage{mathtools}
\usepackage{tikz}
\usepackage{comment}
\usepackage{hyperref}

\hypersetup{
    colorlinks=true,
    linkcolor=red,
}

\newtheorem{theorem}{Theorem}[section]
\newtheorem{proposition}[theorem]{Proposition}
\newtheorem{lemma}[theorem]{Lemma}

\newtheorem{claim}[theorem]{Claim}
\newtheorem{remark}[theorem]{Remark}
\newtheorem{definition}[theorem]{Definition}

\title{A multilinear version of Phong--Stein rotational curvature}
\author{Alex Rose}
\date{}

\begin{document}
\maketitle
\begin{abstract}
We prove a sharp multilinear estimate for Radon-like transforms under certain curvature assumptions. These assumptions can be viewed as a multilinear version of the Phong--Stein rotational curvature condition. We prove the endpoint result for algebraic hypersurfaces and almost sharp results in the smooth category.
\end{abstract}

\section{Introduction}
Radon-like transforms (also known as geometric averaging operators) have been studied extensively in the literature. These operators have deep connections to many different fields, for example: partial differential equations, Fourier analysis, geometric measure theory. 

The $L^p \to L^q$ mapping properties of these transforms are of particular interest. There has been a vast amount of work in this direction. For example, Littman in \cite{Lit73} proved the $L^\frac{{n + 1}}{n} \to L^{n + 1}$ boundedness for the convolution with the surface measure of compact hypersurfaces with non-zero Gaussian curvature. Tao and Wright in \cite{Tao03} and Christ in \cite{Chr98} studied the $L^p$ improvement properties of averages over curves. Gressman in \cite{Gre21} used the Kakeya--Brascamp--Lieb inequality to obtain bounds for Radon-like transforms associated with submanifolds of intermediate dimensions. Subsequently,  in \cite{Gre23} he characterized the averaging operators with the best possible range of local $L^p \to L^q$ boundedness for all codimensions.

An important milestone in the study of geometric averaging operators was the introduction of the rotational curvature condition by Phong and Stein in a groundbreaking paper \cite{Pho86} where they studied it in connection with singular Radon transforms and oscillatory integrals. In the codimension one case nonvanishing rotational curvature is necessary and sufficient for the operator to satisfy the same $L^p$ improvement properties as in the case of convolution with the curved hypersurface measure investigated by Littman.

In this paper we prove a multilinear bound for Radon-like transforms under an assumption that can be seen as a multilinear generalization of the Phong--Stein rotational curvature condition. This condition captures both transversality and curvature properties of the underlying hypersurfaces.

We work in the following setting: let $\pi_k: \mathbb{R}^n \times \mathbb{R}^n \to \mathbb{R}$ for $1 \leq k \leq m$. For each $\pi_k$ and each $x \in \mathbb{R}^n$ we have the associated hypersurface defined by $$\prescript{x}{} \Sigma_k := \{y \mid \pi_k(x, y) = 0, \nabla_y \pi_k (x, y), \nabla_x \pi_k(x, y) \neq 0\}.$$ Let $\eta_k :\mathbb{R}^n \times \mathbb{R}^n \to [0, +\infty)$ be a smooth compactly supported function. Then for each $k$ we can define the corresponding Radon-like transform by setting 
$$T_kf(x) := \int_{\prescript{x}{} \Sigma_k} f(y) \eta_k(x, y) d \mathcal{H}^{n - 1}(y) $$

Now we are ready to state our first result.
\begin{theorem} \label{localTheorem}
    Assume that $\pi_1, \ldots, \pi_m$ are polynomials. Fix a point $x^* \in \mathbb{R}^n$ and points  $y_1^*  \in \prescript{x^*}{} \Sigma_1, \ldots, y_m^* \in \prescript{x^*}{} \Sigma_m$. For each $k = 1, \ldots, m$ consider the matrix $$A_k = \begin{pmatrix}
    0 & \frac{\partial \pi_k}{\partial y_j} \\
    \frac{\partial \pi_k}{\partial x_i} & \frac{\partial^2 \pi_k}{\partial x_i \partial y_j}
    \end{pmatrix}$$ at the point $(x^*, y^*_k)$. Let $L_k := \text{Im}(A_k) \cap (\{0\} \times \mathbb{R}^n) \subseteq \mathbb{R}^n$ - the linear combinations of columns of $A_k$ whose first coordinate is equal to zero, viewed as a subspace of $\mathbb{R}^n$. 
    Consider $q_1, \ldots, q_m > 0$ and let $d_k = \dim L_k$ for $k = 1, \ldots, m$. 
    Assume that
    \begin{itemize}
        \item $\sum_{k = 1}^m \frac{q_k d_k}{d_k + 1} = n$
        \item $\sum_{k : \frac{\partial \pi_k}{\partial x_i} \in V} \frac{q_k}{d_k + 1} \dim (L_k \cap V) \leq \dim V$ for any linear subspace $V \subseteq \mathbb{R}^n$.
    \end{itemize}
    If $\eta_k$ is supported in a sufficiently small neighbourhood of $(x^*, y^*_k)$, then 
$$\int \prod_{k = 1}^m |T_k f_k(x)|^{q_k} dx \lesssim \prod_{k = 1}^m ||f_k||_{\frac{d_k + 1}{d_k}}^{q_k}.$$
\end{theorem}

To clarify the notation, the matrix considered in the theorem has size $(n + 1) \times (n + 1)$. The expression $\frac{\partial \pi_k}{\partial y_j} = (\nabla_y \pi_k)^\top$ denotes a $1 \times n$ row of derivatives of $\pi_k$ with respect to $y_1, \ldots, y_n$. Similarly, $\frac{\partial \pi_k}{\partial x_i} = \nabla_x \pi_k$ stands for the $n \times 1$ column of derivatives of $\pi_k$ with respect to $x_1, \ldots, x_n$ and $\frac{\partial^2 \pi_k}{\partial x_i \partial y_j}$ is the $n \times n$ matrix of the mixed second-order derivatives of $\pi_k$.

The assumptions take into account both transversality and curvature. In the linear case ($m = 1$), the matrix $A_1$ is the same matrix as the one considered by Phong and Stein, and the assumptions of Theorem \ref{localTheorem} amount to $L_1 = \mathbb{R}^n$ which is equivalent to non-vanishing rotational curvature. In the case of higher order of linearity ($m > 1$) we also start taking into account the transversality considerations between different hypersurfaces. In the $n$-linear case, when $m = n$ and $d_1 = \ldots = d_m = 1$, $q_1 = \ldots = q_m = 2$, the curvature becomes irrelevant and the only assumption is that the vectors $\nabla_x \pi_1, \ldots, \nabla_x \pi_m$ are linearly independent.

In recent years there have been many papers dedicated to the study of multilinear averaging operators (see, for example, \cite{Ben13, Bor25, Gra10, Gra23}). Typically these operators are defined by averaging $f_1 \otimes \ldots \otimes f_m$ over a certain submanifold $S_x$ (that depends on $x \in \mathbb{R}^n$): 
$$T(f_1, \ldots, f_m)(x) = \int_{S_x} f_1(y_1) \ldots f_m(y_m) dS_x(y), \text{ where }y = (y_1, \ldots, y_m) \in (\mathbb{R}^{n})^m.$$ There is in fact a rather direct connection between inequalities of the type considered above and these multilinear operators: namely, if one takes $S_x \subseteq (\mathbb{R}^n)^m$ to be the product of hypersurfaces $S_x = \prescript{x}{}\Sigma_1 \times \ldots \times \prescript{x}{}\Sigma_m$, then $T(f_1, \ldots, f_m)(x) \sim T_1f_1(x) \ldots T_mf_m(x)$. Thus, if $q_1 = \ldots = q_m$, Theorem \ref{localTheorem} provides a bound for such operators.

Theorem \ref{localTheorem} can be extended to the more general case of smooth maps $\pi_k$ but with two caveats:
\begin{itemize}
    \item The inequality is established only up to the endpoint.
    \item There is an additional assumption that  $\prescript{x}{}\Sigma_k$ satisfy a rather weak curvature condition $(\mathcal{C})$ from \cite{Chr99}. 
\end{itemize}
We define the latter condition below (see also Definition 8.4 and Example 8.8 in \cite{Chr99}).

\begin{definition}
    If a map $\pi: \mathbb{R}^n \times \mathbb{R}^n \to \mathbb{R}$ satisfies $\pi(x^*, y^*) = 0$ and $\nabla_x \pi, \nabla_y \pi \neq 0$ at $(x^*, y^*)$, then in a neighbourhood of $(x^*, y^*)$ it is possible to introduce coordinates $x = (x', x_n)$ and $y = (y', y_n)$ with $x', y' \in \mathbb{R}^{n - 1}$ such that locally $$\{x \mid \pi(x, y^*) = 0\} = \{x_n = 0\} \text{ and } \{y \mid \pi(x^*, y) = 0\} = \{y_n = 0\}.$$ In this case, we say that $\pi$ satisfies the condition $(\mathcal{C})$ if there exist indices $1 \leq i, j \leq n - 1$ for which the Taylor expansion of $\frac{\partial^2 \pi}{\partial x_i \partial y_j}$ with respect to $(x', y')$ does not vanish at $(x^*, y^*)$.
\end{definition}

The precise statement of the smooth version of Theorem \ref{localTheorem} is as follows:

\begin{theorem} \label{smoothTheorem}
Let $\pi_1, \ldots, \pi_m : \mathbb{R}^n \times \mathbb{R}^n \to \mathbb{R}$ be smooth maps. Assume that for some point $x^* \in \mathbb{R}^n$ and some $y^*_k \in \prescript{x^*}{} \Sigma_k$ the same scaling and subspace assumptions as in Theorem \ref{localTheorem} are satisfied. Assume further that the exponents $q_1, \ldots, q_m$ are rational and each $\pi_k$ satisfies the condition $(\mathcal{C})$ at $(x^*, y_k^*)$.

If  $\eta_k$ is supported in a sufficiently small neighbourhood of $(x^*, y^*_k)$, then the set of $m$-tuples $(p_1, \ldots, p_m)$ such that the inequality
$$\int \prod_{k = 1}^m |T_k f_k(x)|^{q_k} dx \lesssim \prod_{k = 1}^m ||f_k||_{p_k}^{q_k}$$ holds contains the point 
$$(\frac{d_1 + 1}{d_1}, \ldots, \frac{d_m + 1}{d_m})$$ in its closure.
\end{theorem}

\subsection{AI usage}
All the results and proofs of this paper have been obtained without the use of AI. The proof of Theorem \ref{localTheorem} was then formalized in Lean using ChatGPT 6.1 Sol and can be found at this \href{https://github.com/alexroze-upenn/A-multilinear-version-of-Phong-Stein-rotational-curvature}{link}. The Lean proof assumes Gressman's criterion for boundedness of Radon-like transforms \cite{Gre22} as a hypothesis. As part of this process, Propositions \ref{WiggleRoomProposition}, \ref{geometricBound} and Lemmas \ref{BLInequalityLemma}, \ref{integralBoundLemma} were also formalized. ChatGPT 6.1 Sol was also used for proofreading the text.

\section{Preliminary facts}
Notation:
\begin{itemize}
    \item We write $A \lesssim_{\alpha} B$ to denote $A \leq CB$ for some constant $C$ that may depend on the parameter(s) $\alpha$.
    \item For $r > 0$, we denote the open ball of radius $r$ centered at $0$ by $B_r$.
    \item $\mathcal{H}^k$ denotes the $k$-dimensional Hausdorff measure.
    \item For a subset $A$ of an $n$-dimensional Euclidean space, $|A|$ denotes the Lebesgue measure of $A$.
    \item For a (usually finite) set $A$, we denote the cardinality of $A$ by $\#A$.
    \item If $\pi: \mathbb{R}^n \to \mathbb{R}^{n'}$ is a polynomial function with coordinate functions $\pi^1, \ldots, \pi^{n'}$, then we denote $\deg \pi := \prod_{k = 1}^{n'} \max\{1, \deg \pi^k\}$.
    \item If $M$ is a smooth manifold, then $TM$ denotes its tangent bundle, while $T_xM$ denotes the tangent space at the point $x \in M$.
    \item For a linear subspace $V$ of a Euclidean space, we denote by $P_V$ the orthogonal projection onto $V$.
\end{itemize}

\subsection{Testing condition for Radon-like transforms}

The proof is based on the criterion for boundedness of Radon-like transforms established by Gressman in \cite{Gre22}. We first introduce the notation. Let $\pi: \mathbb{R}^n \times \mathbb{R}^n \to \mathbb{R}^{n'}$ be a map. We define $d_x \pi := \bigwedge_{i = 1}^{n'} (\sum_{l = 1}^n \frac{\partial \pi^i}{\partial x_l} dx_l)$ where the $\pi^i$ are the coordinates of $\pi$ meaning that $\pi = (\pi^1, \ldots, \pi^{n'})$. In other words, $d_x \pi$ is the alternating $n'$-linear form such that for any $n'$ vectors $v_1, \ldots, v_{n'}$, 
$$d_x \pi (v_1, \ldots, v_{n'}) = \det (\sum_{l = 1}^n \frac{\partial \pi^i}{\partial x_l} v_j^l)_{i, j}.$$ Similarly, we denote $d_y \pi := \bigwedge_{i = 1}^{n'} (\sum_{l = 1}^n \frac{\partial \pi^i}{\partial y_l} dy_l)$. Next, for any $n$-tuple $\omega = (\omega_1, \ldots, \omega_n) \in \mathbb{R}^{n \times n}$ we define 
$$||d_x \pi||_{\omega} := \left(\frac{1}{n'!}\sum_{1 \leq i_1, \ldots, i_{n'} \leq n} |d_x \pi (\omega_{i_1}, \ldots, \omega_{i_{n'}})|^2 \right)^\frac{1}{2}.$$ We will also write $||d_x \pi||$ to denote $||d_x \pi||_\omega$ where $\omega = (e_1, \ldots, e_n)$ is the standard basis.

Finally, for each $x \in \mathbb{R}^n$ we can define the associated submanifold as $$\prescript{x}{} \Sigma := \{y \in \mathbb{R}^n \mid \pi(x, y) = 0, d_x \pi(x, y) \neq 0, d_y \pi(x, y) \neq 0\}.$$ The Radon-like transform is then given by the integral over this submanifold:
$$ Tf(x) := \int_{\prescript{x}{} \Sigma} f(y) w(x, y) d \sigma(y),$$ where $w$ is a continuous non-negative function and $\sigma$ is the coarea measure defined as $\sigma = \frac{1}{||d_y\pi||}\mathcal{H}^{n - n'}$.  The main result of \cite{Gre22} is the following necessary and sufficient condition for the boundedness of multilinear Radon-like transforms.

\begin{theorem}\label{GressmanTheorem}
    Let $\pi_1, \ldots, \pi_m$ be polynomial maps such that $\pi_k : \mathbb{R}^n \times \mathbb{R}^n \to \mathbb{R}^{n'_k}$ and let $p_1, \ldots, p_m > 1$ and $q_1, \ldots, q_m > 0$ be numbers satisfying $$\sum_{k = 1}^m \frac{q_k n'_k}{p_k} = n.$$ Consider continuous weight functions $w_1, \ldots, w_m \geq 0$ and define the operators $T_1, \ldots, T_m$ as above. 
    Let $[[T]]$ denote the supremum over all $x \in \mathbb{R}^n$ and all $\omega \in SL(n)$ of the expression
    $$ \prod_{k = 1}^m \left( \int_{\prescript{x}{} \Sigma_k} \frac{w_k(x, y_k)^{p'_k}}{||d_x\pi_k(x, y_k)||_{\omega}^{p'_k - 1}}d\sigma_k(y_k) \right)^\frac{q_k}{p'_k}.$$
    Then the bound $$\int \prod_{k = 1}^m |T_k f_k|^{q_k} \lesssim \prod_{k = 1}^m ||f_k||_{p_k}^{q_k}$$ holds if and only if $[[T]] < \infty$. Moreover, the implicit constant in the previous inequality is bounded by $C [[T]] \prod_{k = 1}^m (\deg \pi_k)^\frac{q_k}{p_k}$ where $C$ depends only on $n, n'_k, p_k$ and $q_k$.

\end{theorem}
\begin{remark}
    The dependence of the constant on the degrees of the polynomials $\pi_1, \ldots, \pi_m$ will be crucial for extending Theorem \ref{localTheorem} to non-polynomial averages.
\end{remark}
In our case, the supports of the weight functions will be compact, so there will be no real difference between $\sigma_k$ and $\mathcal{H}^{n - n'_k}$ because $||d_y \pi_k|| \sim 1$ on the support of $w_k$ assuming it is sufficiently small. Moreover, we are interested specifically in the case of hypersurfaces so that $n'_k = 1$ for all $k$. In this case $d_x \pi_k$ can be identified with the vector $\nabla_x \pi_k$ and the quantity $||d_x \pi_k||_{\omega}$ becomes $$||d_x \pi_k||_{\omega} = (\sum_{l = 1}^n \langle \nabla_x \pi_k, \omega_l \rangle^2)^\frac{1}{2}$$ which is the Euclidean norm of the vector $\omega^\top d_x\pi_k$ if we view $\omega$ as a matrix. Thus, in our situation it suffices to check that the following expression

$$ \prod_{k = 1}^m \left( \int_{\prescript{x}{} \Sigma_k} \frac{w_k(x, y_k)^{p'_k}}{||Wd_x\pi_k(x, y_k)||^{p'_k - 1}}d\mathcal{H}^{n - 1}(y_k) \right)^\frac{q_k}{p'_k}$$ is uniformly bounded for all $x$ and all $W \in SL(n)$.

\subsection{Invariance of the multilinear rotational curvature}
It is natural to expect that the condition appearing in Theorem \ref{localTheorem} should depend only on the hypersurfaces $\prescript{x}{} \Sigma_k$ but not on the choice of the defining functions $\pi_k$. It turns out that this is indeed the case.
\begin{proposition} \label{invarianceProposition}
    Consider smooth maps $\pi_1, \pi'_1, \ldots, \pi_m, \pi'_m : \mathbb{R}^n \times \mathbb{R}^n \to \mathbb{R}$ and assume that for a small radius $r > 0$ and $x^*, y_1^*, \ldots, y_m^* \in \mathbb{R}^n$ satisfying $\pi_i(x^*, y^*_i) = 0$ we have 
    $$\pi_k(x, y) = 0 \Leftrightarrow \pi'_k (x, y) = 0$$ whenever $||(x, y) - (x^*, y^*_k)|| < r$ and $ 1 \leq k \leq m$.
    Assume further that we also have $\nabla_x \pi_k ,\nabla_y \pi_k, \nabla_x \pi'_k, \nabla_y \pi'_k \neq 0$ at $(x^*, y_k^*)$. Then at $(x^*, y^*_1, \ldots, y^*_m)$ we have the following:
    \begin{itemize}
        \item $\frac{\partial \pi_1}{\partial x_i}, \ldots, \frac{\partial \pi_m}{\partial x_i}$ are linearly independent if and only if $\frac{\partial \pi'_1}{\partial x_i}, \ldots, \frac{\partial \pi'_m}{\partial x_i}$ are linearly independent.
        \item $L_k = L'_k$, where $L'_k$ is the subspace corresponding to $\pi'_k$ (as defined in Theorem \ref{localTheorem}).
    \end{itemize}
\end{proposition}

\begin{proof}
    First, by reducing $r$ if necessary we may assume that $\nabla_x \pi_k, \nabla_y \pi_k \neq 0$ whenever $||(x, y) - (x^*, y^*_k)|| < r$. Then locally for each $y$ the hypersurfaces $\Sigma^y_k := \{x \mid  \pi_k(x, y) = 0\}$ are the same for $\pi_k$ and for $\pi'_k$. Let $\bm{n}_k(x, y)$ denote the unit normal vector to the hypersurface $\Sigma^y_k$ at the point $x \in \Sigma^y_k$. We will reformulate the rotational curvature condition purely in terms of the vectors $\bm{n}_1, \ldots, \bm{n}_m$ which are intrinsic and independent of the defining equations. To be precise, the proposition will immediately follow from the following claim.
    \begin{claim}
        For fixed $x$, each $\bm{n}_k$ is (locally) a smooth map $\prescript{x}{}\Sigma_k \to S^{n - 1}$. In particular, one may consider its differential $d\bm{n}_k : T\prescript{x}{}\Sigma_k \to TS^{n - 1}$. The following holds:
        \begin{itemize}
            \item For each $k = 1, \ldots, m$ the vector $\frac{\partial \pi_k}{\partial x_i}$ is proportional to $\bm{n}_k$.
            \item For each $k = 1, \ldots, m$ we have $L_k = \text{Im } d\bm{n}_k + \text{span } \bm{n}_k$.
        \end{itemize}
    \end{claim}
    \begin{proof}
        The first bullet point is immediate from the definition of $\Sigma_k^y$. To see that the second bullet point holds, notice that every vector in $L_k = \text{Im } A_k \cap (\{0\} \times \mathbb{R}^n)$ is of the form $A_kv$ where $v = (\alpha,  u)$ with $\alpha \in \mathbb{R}$ and $u \in \mathbb{R}^n$ is orthogonal to $\nabla_y \pi_k$. This means that $u$ belongs to the tangent space of $\prescript{x}{}\Sigma_k$. Consequently, $A_kv = \alpha \nabla_x \pi_k + \frac{\partial}{\partial u} \nabla_x \pi_k$. Since $\nabla_x \pi_k$ is proportional to $\bm{n}_k$ it must be that $\nabla_x \pi_k = f_k \bm{n}_k$ for some nonzero scalar function $f_k$. Therefore, 
        $$A_kv = \alpha f_k \bm{n}_k + f_k \frac{\partial}{\partial u} \bm{n}_k + \frac{\partial f_k}{\partial u} \bm{n}_k = (\alpha f_k + \frac{\partial f_k}{\partial u}) \bm{n}_k + f_k \frac{\partial}{\partial u} \bm{n}_k$$ and this expression can take any value in (and only in) $\text{Im } d\bm{n}_k + \text{span } \bm{n}_k$.
    \end{proof}
\end{proof}

\subsection{On the necessity of non-vanishing rotational curvature in the multilinear case}
It is well understood that in the linear case non-vanishing rotational curvature is necessary for the operator to exhibit the best possible $L^p$ improvement properties. In the multilinear case we only have the following result:
\begin{proposition}
    Assume that we are given $m$ matrices of the form  
    $$A_k= \begin{pmatrix}
    0 & a^k_j\\
    b^k_i &  c^k_{ij}
    \end{pmatrix} \text{ for } k = 1, \ldots, m.$$ 
    Here $a^k$ is a $1 \times n$ row, $b^k$ is an $n \times 1$ column and $c^k$ is an $n \times n$ matrix. Assume that $a^1, \ldots,  a^m, b^1, \ldots, b^m \neq 0$ and define $L_k$ as in Theorem \ref{localTheorem}, that is 
    $$L_k = \mathbb{R} b^k + \{c^k v \mid a^k v = 0\}.$$
    Let $d_k = \dim L_k$ and $q_1, \ldots, q_m > 0$, assume that $\sum_{k = 1}^m\frac{q_k d_k}{d_k + 1} = n$ and that there exists a linear subspace $V \subseteq \mathbb{R}^n$ such that $$\sum_{k : b^k \in V} \frac{q_k}{d_k + 1} \dim (L_k \cap V) > \dim V.$$
    Then there exist $\pi_1, \ldots, \pi_m : \mathbb{R}^n \times \mathbb{R}^n \to \mathbb{R}$ such that at the origin $$\begin{pmatrix}
    0 & \frac{\partial \pi_k}{\partial y_j} \\
    \frac{\partial \pi_k}{\partial x_i} & \frac{\partial^2 \pi_k}{\partial x_i \partial y_j}
    \end{pmatrix} =  \begin{pmatrix}
    0 & a^k_j\\
    b^k_i &  c^k_{ij}
    \end{pmatrix} \text{ for } k = 1, \ldots, m$$ and the bound $$\int \prod_{k = 1}^m |T_kf_k(x)|^{q_k} dx \lesssim \prod_{k = 1}^m ||f_k||_{\frac{d_k + 1}{d_k}}^{q_k}$$ does not hold for any cutoff functions satisfying $\eta_k(0, 0) > 0$.
\end{proposition}
This implies, in particular, that Theorem \ref{localTheorem} provides a necessary and sufficient condition in the case when $\pi_k$'s are polynomials that are linear in both $x$ and $y$.
\begin{proof}
    Let $$\pi_k := \sum_{i = 1}^n b^k_i x_i + \sum_{j = 1}^n a^k_j y_j + \sum_{i, j = 1}^nc^k_{ij}x_i y_j$$ for $k = 1, \ldots, m$. Then it clearly satisfies the matrix equality at the origin. Assume now that there is some linear $V$ such that $$\sum_{b^k \in V} \frac{q_k}{d_k + 1} \dim(L_k \cap V) > \dim V.$$
     Take 
     $$W = R^{\dim V - n} P_V + R^{\dim V}P_{V^\bot}$$ 
     where $R > 0$ is large. Consider some $k$ with $b^k \in V$. Then we have $d_x \pi_k(0, y)  = b^k + c^k y$ for $y \in \prescript{0}{}\Sigma_k$. Consequently, we have the equality 
     $$Wd_x\pi_k(0, y) = R^{\dim V - n}(b^k + P_V c^k y) + R^{\dim V} P_{V^\bot}(c^ky)$$ 
     The linear map $ P_{V^\bot }(c^k y)$ when restricted to the linear subspace $\prescript{0}{}\Sigma_k = (a^k)^\bot$ has rank 
     $$\dim c^k ( \prescript{0}{}\Sigma_k)- \dim( c^k ( \prescript{0}{}\Sigma_k) \cap V) = d_k - \dim(L_k \cap V).$$
     Therefore, we may find a subset of $\prescript{0}{}\Sigma_k$ of measure $\sim R^{n(\dim (L_k \cap V) - d_k)}$ such that
     $$||P_{V^\bot}(c^ky)|| \lesssim R^{-n}$$ 
     on this subset. In this case $$||W d_x\pi_k(0, y)|| \lesssim R^{\dim V - n} + R^{\dim V} \cdot R^{-n} \lesssim R^{\dim V - n}$$ on a set of measure $\sim R^{n(\dim (L_k \cap V) - d_k)}$. Thus, we have the lower bound
     $$\int_{\prescript{0}{}\Sigma_k}\frac{\eta_k(0, y) d\mathcal{H}^{n - 1}(y)}{||Wd_x \pi_k(0, y)||^{d_k}} \gtrsim R^{n (\dim(L_k \cap V) - d_k) + d_k(n - \dim V)} = R^{n \dim(L_k \cap V) - d_k \dim V}.$$
     For $k$ that do not satisfy $b^k \in V$ we have the trivial lower bound $$\int_{\prescript{0}{}\Sigma_k}\frac{\eta_k(0, y)d\mathcal{H}^{n - 1}(y)}{||Wd_x \pi_k(0, y)||^{d_k}} \gtrsim R^{-d_k\dim V}$$
     due to the upper bound $||Wd_x \pi_k|| \lesssim R^{\dim V}$. Consequently,
     $$\prod_{k = 1}^m \left( \int_{\prescript{0}{}\Sigma_k}\frac{\eta_k(0, y)d\mathcal{H}^{n - 1}(y)}{||Wd_x \pi_k(0, y)||^{d_k}}\right)^{\frac{q_k}{d_k + 1}} \gtrsim R^S $$
     where $$S = -\dim V \sum_{k = 1}^m \frac{q_k d_k}{d_k + 1} + n\sum_{b^k \in V} \frac{q_k}{d_k + 1}\dim (L_k \cap V).$$ Since we know that $\sum_{k = 1}^m \frac{q_k d_k}{d_k + 1} = n$, we get that in fact $S = n(-\dim V + \sum_{b^k \in V} \frac{q_k}{d_k + 1} \dim (L_k \cap V)) > 0$. Therefore, $$\prod_{k = 1}^m \left( \int_{\prescript{0}{}\Sigma_k}\frac{\eta_k(0, y) d\mathcal{H}^{n - 1}(y)}{||Wd_x \pi_k(0, y)||^{d_k}}\right)^{\frac{q_k}{d_k + 1}} \to\infty \text{ as } R \to \infty$$
     Gressman's criterion implies that the bound $$\int \prod_{k = 1}^m |T_kf_k(x)|^{q_k} dx \lesssim \prod_{k = 1}^m ||f_k||_{\frac{d_k + 1}{d_k}}^{q_k}$$ does not hold.
\end{proof}
This proposition, however, does not imply that no maps $\pi_1, \ldots, \pi_m$ with associated matrices $A_1, \ldots, A_m$ can satisfy the inequality.

\subsection{A Brascamp--Lieb type inequality}
In this subsection we prove that the condition from Theorem \ref{localTheorem} is sufficient for an inequality that resembles the celebrated Brascamp--Lieb inequality. We refer the reader to \cite{Ben7, Ben17, Lie90} for fundamental results regarding this inequality. 

Assume that we are given several injective linear operators $B_1, \ldots, B_m$, each defined on a Euclidean space and taking values in $\mathbb{R}^n$, together with vectors $v_k \in \mathbb{R}^n$ for each $k = 1, \ldots, m$. Let $S_k = \text{range } B_k$ and $L_k = \text{span } v_k + S_k$. We are assuming that $v_k \not \in S_k$ so that $d_k := \dim L_k = \dim S_k + 1$. We also fix numbers $p_1, \ldots, p_m \geq 0$.

\begin{proposition}\label{WiggleRoomProposition}
    If $$\sum_{k : v_k \in V} p_k \dim (L_k \cap V) \leq \dim V \text{ for any linear } V \subseteq \mathbb{R}^n,$$ then there exists $\varepsilon > 0$ such that
    $$\sum p_k (1 + \dim (S_k \cap V)) \leq \dim V \text{ for any linear } V \subseteq \mathbb{R}^n$$
    where the sum is over $k$ such that $\exists x: ||x|| \leq \varepsilon \text{ and dist} (v_k + B_k x, V) \leq \varepsilon$.
\end{proposition}
The proof is essentially just a compactness argument.
\begin{proof}
    Assume that this is not the case. Then for any $\varepsilon > 0$ there exists $V_\varepsilon$ such that $$\sum p_k (1 + \dim (S_k \cap V_\varepsilon)) > \dim V_\varepsilon.$$
    Using the compactness of the Grassmannian we may find a sequence $\varepsilon_i \to 0$ such that the subspaces $V_{\varepsilon_i}$  all have the same dimension and converge to a certain subspace $V$. Moreover, by passing to a further subsequence if necessary we may assume that the set $$I := \{k \mid \exists x: ||x|| \leq \varepsilon_i \text{ and dist} (v_k + B_k x, V_{\varepsilon_i}) \leq \varepsilon_i\}$$ is the same for all $i$. Then we have that $v_k \in V$ for $k \in I$. Moreover, $\dim(S_k \cap V) \geq \limsup_i \dim(S_k \cap V_{\varepsilon_i})$ for $k \in I$.
    Since $v_k \in V$, we have $\dim(L_k \cap V) = 1 + \dim(S_k \cap V)$, consequently, 
    $$\sum_{k: v_k \in V}p_k \dim(L_k \cap V) \geq \limsup_{i \to \infty} \sum_{k \in I} p_k (1 + \dim(S_k \cap V_{\varepsilon_i})) > \dim V$$
\end{proof}

The assumptions of the preceding proposition imply a Brascamp--Lieb type bound. To state this result we need to introduce the following two quantities.

\begin{definition}
    Fix $\varepsilon > 0$. Consider an injective linear map $B : E \to \mathbb{R}^n$ from a Euclidean space $E$ and a vector $v \in \mathbb{R}^n \setminus \text{range } B$. We define
\begin{itemize}
    \item $Q(W) = Q(v, B, W):= ||Wv \wedge WBe_1 \wedge \ldots \wedge WBe_{\dim E}||$ for an orthonormal basis $e_1, \ldots, e_{\dim E} \in E$,
    \item $\Omega(W) = \Omega(v, B, W) := \mathcal{H}^{\dim E} \{\frac{W(v + Bh)}{||W(v + Bh)||} \mid h \in B_\varepsilon\}.$
\end{itemize}
\end{definition}
We note that the first expression does not depend on the choice of the orthonormal basis. We also remark that both $Q$ and $\Omega$ are homogeneous in $W$ of degrees $\dim E + 1$ and $0$ respectively.

Now let $Q_k(W) = Q(v_k, B_k, W)$ and $\Omega_k(W) = \Omega(v_k, B_k, W)$ be defined as above with $B = B_k$ and $v = v_k$.

\begin{lemma} \label{BLInequalityLemma}
Fix $p_1, \ldots, p_m > 0$ such that $\sum_{k = 1}^m p_k d_k = n$. 
Let $\mathcal{U}$ be the set of tuples $(v_1, \ldots, v_m, B_1, \ldots, B_m, \varepsilon)$ where 
\begin{itemize}
    \item $v_k \in \mathbb{R}^n$,
    \item $B_k: \mathbb{R}^{d_k - 1} \to \mathbb{R}^n$ is linear and injective,
    \item $\varepsilon \in \mathbb{R}_{>0}$,
    \item $v_k \not \in S_k := \text{range } B_k$
\end{itemize}
such that the following is satisfied:
$$\sum p_k (1 + \dim (S_k \cap V)) \leq \dim V \text{ for any linear } V \subseteq \mathbb{R}^n,$$ where the sum is over $k$ such that $\exists x : ||x|| \leq \varepsilon \text{ and dist} (v_k + B_k x, V) \leq \varepsilon$.   
Then for any compact subset $K \subseteq \mathcal{U}$ there is a constant $C$ such that for all $W \in GL(n)$ we have 
$$ |\det W| \leq C \prod_{k = 1}^m \left(\frac{Q_k(W)}{\Omega_k(W)}\right)^{p_k} \text{ for } (v_1, \ldots, v_m, B_1, \ldots, B_m, \varepsilon) \in K.$$
\end{lemma}

Before proceeding with the proof we explain the connection with the Brascamp--Lieb inequality. A special case of that inequality is a bound of the form
$$|E| \lesssim \prod_{k = 1}^m \mathcal{H}^{d_k}(P_{L_k} E)^{p_k}$$
valid for suitable subspaces $L_k$ and exponents $p_k$. In our case, if we let $E$ be the simplex given by the convex hull of the origin and the rows of $W$, then $|\det W| \sim |E|$ and $\mathcal{H}^{d_k}(P_{L_k}E) \sim Q_k(W)$. Thus, apart from the  factors $\Omega_k(W)$ in the denominators, the conclusion of Lemma \ref{BLInequalityLemma} has the same form as this projection inequality for simplices. 

We also remark that the parameter space $\mathcal{U}$ is open. This means that the uniform bound for $C$ over compact sets is equivalent to a uniform bound in a neighbourhood of each tuple $(v_1, \ldots, v_m, B_1, \ldots, B_m, \varepsilon) \in \mathcal{U}$.

\begin{proof}[Proof of Lemma \ref{BLInequalityLemma}] Fix some $(v_1, \ldots, v_m, B_1, \ldots, B_m, \varepsilon) \in K$. The right-hand side of the inequality is homogeneous in $W$ of degree $\sum_{k = 1}^m p_k d_k = n$, so it is enough to consider the case $|\det W| = 1$. Using singular value decomposition we may write $W = RDU^{\top}$ where $U = (u_1, \ldots, u_n)$ and $R$ are orthogonal matrices and $D = \text{diag}(e^{\lambda_1}, \ldots, e^{\lambda_n})$ with $\lambda_1 + \ldots + \lambda_n = 0$ and $\lambda_1 \geq \ldots \geq \lambda_n$. Define $V_0 = \mathbb{R}^n$, $V_j := \text{span}(u_{j + 1}, \ldots, u_n)$ and let $$c_{kj} = \dim P_{V_j^\bot}S_k = \dim P_{S_k}\text{span}(u_1, \ldots, u_j)$$ and $\tau_k = \max \{j \mid \exists x : ||x|| < \varepsilon \text{ and dist} (v_k + B_k x, V_j) < \varepsilon\}$.

\begin{proposition}\label{Omega/QBoundProposition}
    $$\frac{\Omega_k(W)}{Q_k(W)} \lesssim_U \sum_{i = 0}^{\tau_k} \exp(-\lambda_{i + 1}d_k - \sum_{j = 1}^i(c_{kj} - c_{k, j - 1})(\lambda_j - \lambda_{i + 1}))$$
\end{proposition}

\begin{proof}
We will prove this bound via the following integral equality.
\begin{claim}\label{IntegralEqualityClaim}
    $$\frac{\Omega_k(W)}{Q_k(W)} = \int_{||x|| \leq \varepsilon} ||W(v_k + B_kx)||^{-d_k} dx.$$
\end{claim}
\begin{proof}
     The differential of the map $x \mapsto \frac{x}{||x||}$ is given by $\frac{1}{||x||} P_{x^\bot}$. Consequently the differential of the map $x \mapsto \frac{W(v_k + B_k x)}{||W(v_k + B_kx)||}$ is given by
     $$\frac{1}{||S(x)||}P_{S(x)^\bot}WB_k$$
     where $S(x) = W(v_k + B_kx)$.
     If $e_1, \ldots, e_{d_k - 1}$ is an orthonormal basis of the domain of $B_k$, then a change of variables shows that 
     $$\Omega_k(W) = \int_{||x|| \leq \varepsilon} \frac{||P_{S(x)^\bot}WB_k(e_1) \wedge \ldots \wedge P_{S(x)^\bot}WB_k(e_{d_k - 1})||}{||S(x)||^{d_k - 1}}dx.$$
     
     Using the fact that for any unit vector $w$ and vectors $w_1, \ldots, w_k$  the equality $||w \wedge w_1 \wedge \ldots \wedge w_k|| = ||P_{w^\bot}w_1 \wedge \ldots \wedge P_{w^\bot}w_k||$ holds we get that the integrand is in fact equal to
     $$\frac{||S(x) \wedge WB_k(e_1) \wedge \ldots \wedge WB_k(e_{d_k - 1})||}{||S(x)||^{d_k}} = \frac{Q_{k}(W)}{||W(v_k + B_k x)||^{d_k}}.$$
     This yields the desired equality.
\end{proof}

Let $g(x) := ||W(v_k + B_kx)||$  so that $g(x) \geq \max_j e^{\lambda_j} |\langle u_j, v_k + B_k x\rangle|$ whenever $||x|| \leq \varepsilon$. By construction, the linear map $$x \mapsto (\langle u_j, B_kx\rangle )_{j \in I_k}, \text{where } I_k = \{j \mid c_{k, j} - c_{k, j - 1} = 1\}$$ is nondegenerate. Consequently, for every $i$ we have the bound 

$$|\{ x \in B_\varepsilon \mid g(x) \leq e^t\}| \lesssim_U \exp(-\sum_{j = 1}^i (c_{kj} - c_{k, j - 1})(\lambda_j - t)).$$
We also know that $g(x) \gtrsim e^{\lambda_{\tau_k + 1}}$.
Therefore,
$$
    \int_{||x|| \leq \varepsilon} g(x)^{-d_k} dx = d_k\int_{-\infty}^\infty e^{-d_kt}|\{g \leq e^t\}| dt \sim \sum_{i = 0}^{\tau_k} \int_{e^{\lambda_{i + 1}} \lesssim e^t \lesssim e^{\lambda_i}}e^{-d_kt}|\{g \leq e^t\}| dt
$$
where we use the convention $\lambda_0 = +\infty$.
Since the $i$-th integrand is bounded by $$e^{-d_kt}|\{g \leq e^t\}| \lesssim \exp(-\sum_{j = 1}^i(c_{kj} - c_{k, j - 1})\lambda_j - t(d_k - c_{ki}))$$ and $c_{ki} < d_k$, we get that the $i$-th integral is bounded by
$$ \exp(-\lambda_{i + 1} d_k - \sum_{j = 1}^i(c_{kj} - c_{k, j - 1})(\lambda_j - \lambda_{i + 1})).$$
\end{proof}

Notice that we have the following equality by summation by parts
$$\sum_{j = 1}^i(c_{kj} - c_{k, j - 1})(\lambda_j - \lambda_{i + 1})=  \sum_{j = 1}^i c_{kj} (\lambda_j - \lambda_{j + 1}).$$
Let $\gamma_j := \lambda_j - \lambda_{j + 1} \geq 0$. Then since $\sum_{j = 1}^n \lambda_j = 0$ we can again use summation by parts to write 
$$\lambda_{i + 1} = \sum_{j = 1}^i\frac{-j}{n}\gamma_j + \sum_{j = i + 1}^{n - 1} \frac{n - j}{n}\gamma_j $$
Therefore, we can rewrite everything in terms of $\gamma_j$:
$$-\lambda_{i + 1}d_k - \sum_{j = 1}^i(c_{kj} - c_{k, j - 1})(\lambda_j - \lambda_{i + 1}) = \sum_{j = 1}^i (\frac{d_k j}{n} - c_{kj})\gamma_j  + \sum_{j = i + 1}^{n - 1} -\frac{d_k(n - j)}{n} \gamma_j.$$
If $i \leq \tau_k$, then the coefficient before $\gamma_j$ is bounded from above by $$\frac{-d_k(n - j)}{n} + \mathbbm{1}_{j \leq \tau_k}(d_k - c_{kj}).$$
For $j \geq i + 1$ this is because $d_k - c_{kj} \geq 0$, while for $j \leq i$ this follows from the fact that $i \leq \tau_k$. 

Now we raise the bound from Proposition \ref{Omega/QBoundProposition} to the power of $p_k$ and multiply it over $k = 1, \ldots, m$. If we define 
$$R_{ki} =  -\lambda_{i + 1}d_k - \sum_{j = 1}^i(c_{kj} - c_{k, j - 1})(\lambda_j - \lambda_{i + 1}),$$
then $\prod_{k = 1}^m (\frac{\Omega_k(W)}{Q_k(W)})^{p_k}$ will be bounded by the sum of terms of the form $\exp(p_1R_{1 i_1} + \ldots + p_m R_{m i_m})$ where $i_k  \leq \tau_k$. Using the observations above we see that the quantity in the exponent is a linear combination of $\gamma_1, \ldots, \gamma_{n - 1}$ where the coefficient of each $\gamma_j$ is bounded from above by
$$ -\frac{n - j}{n}\sum_{k = 1}^m p_k d_k + \sum_{k : j \leq \tau_k} p_k(d_k - c_{kj})$$
Our assumptions imply that $\sum_{k = 1}^m p_k d_k = n$. Moreover, $d_k - c_{kj} = d_k - \dim S_k + \dim(S_k \cap V_j) = 1 + \dim (S_k \cap V_j)$, therefore $$\sum_{k : j \leq \tau_k} p_k(d_k - c_{kj}) \leq \dim V_j = n - j.$$
This means that $p_1R_{1 i_1} + \ldots + p_m R_{m i_m}$ is a linear combination of non-negative numbers $\gamma_j$ with non-positive coefficients. Therefore, we can conclude that $$\prod_{k = 1}^m (\frac{\Omega_k(W)}{Q_k(W)})^{p_k} \lesssim 1.$$

We must note nevertheless that the implicit constant in this inequality depends on the parameters $(v_1, \ldots, v_m, B_1, \ldots, B_m, \varepsilon, U)$. However, an inspection of the argument shows that if we freeze the values of $c_{k, j}$ and $\tau_k$, then all the inequalities above remain valid with a uniform constant even if we replace the tuple $(v_1, \ldots, v_m, B_1, \ldots, B_m, \varepsilon, U)$ by some other tuple in a sufficiently small neighbourhood inside of  $K \times O(n)$. The compactness of $K \times O(n)$ concludes the argument.
\end{proof}

\subsection{An estimate for real algebraic varieties}
In this subsection we will provide a bound on certain integrals over algebraic varieties. To do that, we will first need the following bound on the measure of an algebraic variety. We work in the following setting: let $P : \mathbb{R}^N \to \mathbb{R}^{N - m}$ be a polynomial function and define the $m$-dimensional manifold $V$ by $$V:= \{ x \in \mathbb{R}^N \mid P(x) = 0, \text{rk } dP_x = N - m\}.$$
\begin{proposition}
    The following bound holds for any $r > 0$:
    $$ \mathcal{H}^{m}(V \cap B_r) \lesssim \deg P,$$
    where the implicit constant depends only on $r$, $N$ and $m$.
\end{proposition}
\begin{proof}
    Crofton's formula yields the following equality:
    $$\mathcal{H}^{m}(V \cap B_r) = c_{N, m} \int_{\text{Graff}(N, N - m)} \#(V \cap B_r \cap H) dH.$$
    Here the integral is taken over all $(N - m)$-dimensional affine subspaces of $\mathbb{R}^N$ and $c_{N, m}$ is a constant that depends only on $N$ and $m$. For a generic $(N - m)$-dimensional affine subspace $H$, the intersection $V \cap H$ consists of finitely many points. Moreover, by Bézout's theorem the number of these points is at most $\deg P$. Consequently, 
    $$\mathcal{H}^{m}(V \cap B_r) \leq c_{N, m} \int_{H \cap B_r \not = \varnothing} \deg P\,  dH \lesssim_r \deg P.$$
\end{proof}

We will also need the following definition.

\begin{definition}
    For a smooth map $F: V \to \mathbb{R}^n$, we say that a subspace $E$ of the tangent space $T_xV$ at $x \in V$ is admissible if $DF_x$ restricted to $E$ is injective and $F(x) \not \in DF_x(E)$.
\end{definition}

Now we fix $\varepsilon > 0$. For a smooth map $F : V \to \mathbb{R}^n$ and an admissible $E$ we can define $Q_E(x, W):= Q(F(x), DF_x\vert_{E}, W)$ as the quantity $Q$ defined above for the vector $F(x)$ and the restriction of $DF_x$ to $E$. Similarly, we define $\Omega_E(x, W) := \Omega(F(x), DF_x\vert_{E}, W)$ and $J_E F(x)$ as the product of the singular values of the restriction of $DF_x$ to $E$.

\begin{proposition}\label{geometricBound}
    Let $F: V \subseteq \mathbb{R}^N \to \mathbb{R}^{n}$ be a polynomial map. For $W \in GL(n)$ define $G(x) := \frac{WF(x)}{||WF(x)||}$. If $\text{rank } DF \geq d - 1$, then
    $$\int_{V \cap B_1} \frac{J_E G(x)}{\Omega_E(x, W)} \lesssim_\varepsilon \deg P \cdot (\deg F)^n$$ uniformly in $W$ and any choice of admissible $E = E_x \in Gr(T_xV, d - 1)$ that makes the integrand integrable.
\end{proposition}
\begin{proof}
Let $\tau_1 \geq \ldots \geq\tau_{d - 1}$ be the singular values of $D G_x$ restricted to $E$. 
\begin{claim}
    We have the lower bound 
    $$\Omega_E(x, W) \gtrsim_\varepsilon \prod_{j = 1}^{d - 1}\min\{1, \tau_j\}.$$
\end{claim}
\begin{proof}
Let $v = \frac{WF(x)}{||WF(x)||}$ and $A = \frac{1}{||WF(x)||}WDF_x$. Notice that if $z \in B_\varepsilon \cap E$ and $\langle Az, v \rangle \leq 0$, then $y := \frac{z}{1 - \langle Az, v \rangle} \in B_\varepsilon \cap E$ and $$v + Ay = \frac{v + DG_x z}{1 -\langle Az, v \rangle}.$$ Consequently, $\Omega_E(x, W)$ is at least the $(d - 1)$-dimensional measure of the image of $\{z \in E \cap B_\varepsilon \mid \langle Az, v \rangle \leq 0\}$ under the map $z \mapsto \frac{v + DG_x z}{||v + DG_x z||}$. A computation completely analogous to the one in the proof of Claim \ref{IntegralEqualityClaim} shows that if $e_1, \ldots, e_{d - 1}$ are the singular vectors of $DG_x$ restricted to $E$, then the Jacobian of the map $z \mapsto \frac{v + DG_x z}{||v + DG_x z||}$ is equal to
$$\frac{||v \wedge DG_x e_1 \wedge \ldots \wedge DG_x e_{d - 1}||}{||v + DG_x z||^d} = \frac{\prod_{j = 1}^{d - 1}\tau_j}{(1 + ||DG_x z||^2)^\frac{d}{2}}$$
because the image of $DG_x$ is orthogonal to $v$. Therefore, on the subset of $E$ given by $$\{z \in B_\varepsilon \cap E \mid |\langle e_j, z \rangle| \leq \frac{1}{\tau_j}\text{ for } j = 1, \ldots, d - 1 \text{ and } \langle Az, v \rangle \leq 0\}$$
of measure $\sim \prod_{j = 1}^{d - 1} \min\{\frac{1}{\tau_j}, \varepsilon\}$ the Jacobian is bounded from below by $\gtrsim \prod_{j = 1}^{d - 1}\tau_j$. This yields the desired result.
\end{proof}
Because of the claim above we have the bound $$\frac{J_E G(x)}{\Omega_E(x, W)} \lesssim_\varepsilon \prod_{j = 1}^{d - 1} \max\{1, \tau_j\}$$ If $\sigma_1 \geq \ldots \geq \sigma_m$ are the singular values of $D_x G$ on the whole space $T_xV$, then we have the inequality $\tau_j \leq \sigma_j$ and consequently, $$\frac{J_E G(x)}{\Omega_E(x, W)} \lesssim_\varepsilon \prod_{j = 1}^m \max\{1, \sigma_j\} \leq \prod_{j = 1}^m \sqrt{1 + \sigma_j^2}$$ uniformly in $E$.

Consider the map $\Phi: V \to \mathbb{R}^N \times S^{n - 1}$ given by $\Phi(x) = (x, G(x))$. Then $J\Phi(x) = \prod_{j = 1}^m \sqrt{1 + \sigma_j^2}$. Therefore, the integral $\int_{V \cap B_1} \frac{J_E G(x)}{\Omega_E(x, W)}$ is bounded by the measure of the image of $B_1 \cap V$ under $\Phi$. Notice that this image can be covered by the union over $i = 1, \ldots, n$ of the algebraic sets of points $(x, y)$ satisfying
\begin{equation*}
        \begin{cases}
            P(x) = 0 \\
            |y|^2 - 1 = 0\\
            y_i (WF(x))_j -y_j (WF(x))_i = 0 \text{ for } j = 1, \ldots, i - 1, i + 1, \ldots, n
        \end{cases}
    \end{equation*}
Applying the previous proposition to each of these algebraic sets for $i = 1, \ldots, n$ we see that the measure of $\Phi(B_1 \cap V)$ is bounded by $\lesssim \deg P \cdot (\deg F)^n$. 
\end{proof}

\section{Proof of the polynomial case} \label{polynomialSection}

Since we can make the supports of the functions $\eta_k$ from Theorem \ref{localTheorem} as small as we like we may assume (by applying a translation if necessary) that $\eta_k$ is supported inside the unit ball $B_1 \subseteq \mathbb{R}^n \times \mathbb{R}^n$. So from now on we will restrict our attention to this ball.
Theorem \ref{localTheorem} will be deduced from the following estimate.

\begin{lemma} \label{integralBoundLemma}
    Consider any $x \in B_1$. Assume that for some admissible choice of $E = E_{k, y_k} \in Gr(T_{y_k} \prescript{x}{}\Sigma_k, d_k - 1)$ we have $$ |\det W| \leq C \prod_{k = 1}^m \left(\frac{Q_{k, E}(y_k, W)}{\Omega_{k, E}(y_k, W)}\right)^\frac{q_k}{d_k + 1}$$ whenever $y_k \in \text{supp } \eta_k(x, \bullet) \cap \prescript{x}{}\Sigma_k$.
    Then $$\prod_{k = 1}^m\left(\int_{\prescript{x}{}\Sigma_k} \frac{\eta_k(x, y_k)}{||Wd_x \pi_k(x, y_k)||^{d_k}} d\mathcal{H}^{n - 1}(y_k)\right)^{\frac{q_k}{d_k + 1}} \lesssim C\cdot (\prod_{k = 1}^m \deg \pi_k)^{O(1)}$$ for any $W \in SL(n)$. The implicit constant depends on $||\eta_1||_\infty, \ldots, ||\eta_m||_\infty$ but not on the maps $\pi_1, \ldots, \pi_m$.
\end{lemma}

\begin{proof}
    Fix $x$. Define the functions $F_k(y) := d_x \pi_k(x, y)$ and $G_k = \frac{WF_k(y)}{|WF_k(y)|}$.
    \begin{claim} \label{JacobianClaim}
        $$J_E G_k(y) = \frac{Q_{k, E}(y, W)}{||WF_k(y)||^{d_k}}$$
    \end{claim}
    \begin{proof}
        The proof is completely analogous to the proof of Claim \ref{IntegralEqualityClaim}. Define $S(y) = WF_k(y)$.
        The differential of the map $x \mapsto \frac{x}{||x||}$ is given by $\frac{1}{||x||} P_{x^\bot}$, consequently, 
        $$DG_k(u) = \frac{1}{||S(y)||}P_{S(y)^\bot}(DS(u)).$$
        Thus if $e_1, \ldots, e_{d_k - 1}$ is an orthonormal basis of $E$, then 
        $$J_E G_k = \frac{||P_{S(y)^\bot}DS(e_1) \wedge \ldots \wedge P_{S(y)^\bot}DS(e_{d_k - 1})||}{||S(y)||^{d_k - 1}}.$$
        Using the fact that for any unit vector $w$ and any vectors $w_1, \ldots, w_k$ the equality $||w \wedge w_1 \wedge \ldots \wedge w_k|| = ||P_{w^\bot}w_1 \wedge \ldots \wedge P_{w^\bot}w_k||$ holds we get that $J_E G_k$ is in fact equal to
        $$\frac{||S(y) \wedge DS(e_1) \wedge \ldots \wedge DS(e_{d_k - 1})||}{||S(y)||^{d_k}} = \frac{Q_{k, E}(y, W)}{||WF_k(y)||^{d_k}}.$$
    \end{proof}
    Therefore,
    \begin{multline*}
        \int_{\prescript{x}{}\Sigma_k} \frac{\eta_k(x, y_k)d\mathcal{H}^{n - 1}(y_k)}{||WF_k(y_k)||^{d_k}} \lesssim \\ \lesssim \sup_{\text{supp } \eta_k(x, \bullet)} \frac{\Omega_{k, E}(y_k, W)}{Q_{k, E}(y_k, W)} \cdot \int_{\prescript{x}{}\Sigma_k} \frac{\eta_k(x, y_k)J_E G_k(y_k)d\mathcal{H}^{n - 1}(y_k)}{\Omega_{k, E}(y_k, W)}
    \end{multline*}
    By Proposition \ref{geometricBound} we have that 
    $$\int_{\prescript{x}{}\Sigma_k} \frac{\eta_k(x, y_k)J_E G_k(y_k)}{\Omega_{k, E}(y_k, W)} d\mathcal{H}^{n - 1}(y_k) \lesssim (\deg \pi_k)^{O(1)}$$
    so that 
    \begin{multline*}
        \prod_{k} \left(\int_{\prescript{x}{}\Sigma_k}\frac{\eta_k(x, y_k)}{||WF_k(y_k)||^{d_k}}d\mathcal{H}^{n - 1}(y_k)\right)^\frac{q_k}{d_k + 1} \lesssim \\ \lesssim(\prod_{k = 1}^m \deg \pi_k)^{O(1)} \cdot \prod_k \sup_{\text{supp } \eta_k(x, \bullet)}  \left( \frac{\Omega_{k, E}(y_k, W)}{Q_{k, E}(y_k, W)} \right)^\frac{q_k}{d_k + 1} \lesssim C(\prod_{k = 1}^m \deg \pi_k)^{O(1)}.
    \end{multline*}

\end{proof}

Theorem \ref{localTheorem} now is a rather straightforward corollary of Lemma \ref{integralBoundLemma} and the criterion for the boundedness of Radon-like transforms.
\begin{proof}[Proof of Theorem \ref{localTheorem}]
    As we discussed above, we may assume that $x^* = y_1^* = \ldots = y_m^* = 0$ using translations. Next, we can view $F_k := d_x \pi_k$ as a smooth map: $F_k: \prescript{x}{}\Sigma_k \to \mathbb{R}^n$. In this case the linear subspace $L_k$ is defined as the span of $d_x \pi_k$ and the image of the differential of $F_k$. Consequently, we can find a linear subspace $H_k$ of dimension $d_k$ such that the restriction of $DF_k$ to $H_k \cap T_0\prescript{0}{}\Sigma_k$ is injective and $L_k$ is the direct sum of $\text{span } d_x \pi_k$ and $DF_k(H_k \cap T_0\prescript{0}{}\Sigma_k)$. Proposition \ref{WiggleRoomProposition} and Lemma \ref{BLInequalityLemma} imply that in a sufficiently small neighbourhood of the origin we have
    
    $$|\det W| \leq C \prod_{k = 1}^m \left(\frac{Q_{k, E}(y_k, W)}{\Omega_{k, E}(y_k, W)}\right)^{\frac{q_k}{d_k + 1}}$$
    
    where $E_{k, y_k} = H_k \cap T_{y_k}\prescript{x}{}\Sigma_k$. If the supports of $\eta_k$ are sufficiently small, then combining Lemma \ref{integralBoundLemma} and Theorem
    \ref{GressmanTheorem} yields the desired conclusion. 
\end{proof}

\begin{remark}
    We make several remarks that will later be used in Section \ref{SmoothSection}.
    
    \paragraph{\textbf{1. Support of $\eta_k$}}As is clear from the proof, there is only one condition on the supports of the functions $\eta_k$: the assumption of Lemma \ref{integralBoundLemma} should hold on them.
         
    \paragraph{\textbf{2. Size of the constant}} Using $||d_y \pi_k|| \sim 1$ on the cutoff supports, the implicit constant in the inequality in Theorem \ref{localTheorem} is bounded by $$\lesssim C(\prod_k \deg \pi_k)^{O(1)},$$ where $C$ is the constant from Lemma \ref{BLInequalityLemma}. A factor of $(\prod_k \deg \pi_k)^{O(1)}$ comes from using Gressman's Theorem \ref{GressmanTheorem}, another factor of  $(\prod_k \deg \pi_k)^{O(1)}$ comes from using Lemma \ref{integralBoundLemma}.
     
    \paragraph{\textbf{3. An equivalent formulation}} When the exponents $q_k$ are all rational and can be written as $q_k = \frac{l_k}{M}$ with $M, l_k \in \mathbb{N}$ the inequality $$\int \prod_{k = 1}^m |T_k f_k(x)|^{q_k} dx \lesssim \prod_{k = 1}^m ||f_k||_{p_k}^{q_k}$$ is equivalent to the following superficially stronger bound
    $$||\prod_{s = 1}^{l_1 + \ldots + l_m} T_{i_s} g_{s}(x) ||_{\frac{1}{M}} \lesssim \prod_{s = 1}^{l_1 + \ldots + l_m}||g_s||_{p_{i_s}},$$ where each $k \in [m]$ appears $l_k$ times among $i_s$. In the case of polynomial hypersurfaces this immediately follows from Gressman's criterion \cite{Gre22}. For general hypersurfaces, to see that the first inequality implies the second one we can normalize $g_s$ so that $||g_s||_{p_{i_s}} = 1$. Then we can set $f_k := \sum_{i_s = k} |g_s|$ and use the positivity of the operators $T_k$ to obtain the bound
    $$||\prod_{s = 1}^{l_1 + \ldots + l_m} T_{i_s} g_{s}(x) ||_{\frac{1}{M}} \leq \left( \int \prod_{k = 1}^m |T_k f_k(x)|^{q_k} dx\right)^M \lesssim 1.$$
\end{remark}

\section{Extension to the $C^\infty$ case} \label{SmoothSection}

In this section it will be convenient to shift gears and redefine Radon-like transforms as 
$$Tf(x) := \int f(\gamma(x, t)) \eta(x, \gamma(x, t)) dt$$
where $\gamma(x, t) = (t, \phi(x, t))$ for some smooth $\phi : \mathbb{R}^n \times \mathbb{R}^{n - 1} \to \mathbb{R}$ and $\eta$ is a smooth cutoff function. This is not restrictive since locally one can always find a parametrization of this form for the hypersurfaces $\prescript{x}{}\Sigma$ considered before.

We can employ the methods used in \cite{Gre23} to extend the result from algebraic varieties to general smooth manifolds. In this case one can establish the analog of Theorem \ref{localTheorem} up to the endpoint.  To do so, we restate Theorem \ref{smoothTheorem} in terms of Radon-like transforms in the form discussed above.

\begin{theorem} \label{smoothTheorem2}
Let $\phi_1, \ldots, \phi_m : \mathbb{R}^n \times \mathbb{R}^{n - 1} \to \mathbb{R}$ be smooth functions and let $\eta_1, \ldots, \eta_m \in C_0^{\infty}(\mathbb{R}^n \times \mathbb{R}^n)$. For each $k = 1, \ldots, m$ define the operator 
$$T_kf(x) := \int f(\gamma_k(x, t)) \eta_k(x, \gamma_k(x, t)) dt$$
where $\gamma_k(x, t) = (t, \phi_k(x, t))$.

Fix some point $x^* \in \mathbb{R}^n$ and some $t_1^*, \ldots, t_m^* \in \mathbb{R}^{n - 1}$ such that $\nabla_x\phi_k(x^*, t^*_k) \neq 0$. For each $k = 1, \ldots, m$ consider the matrix $(\frac{\partial^2 \phi_k}{\partial x_i \partial t_j})_{ij}$ at $(x^*, t_k^*)$ and let $L_k$ be the sum of its image and the line spanned by $\frac{\partial \phi_k}{\partial x_i}$. Consider rational $q_1, \ldots, q_m > 0$ and let $d_k = \dim L_k$ for $k = 1, \ldots, m$. 
    Assume that
    \begin{itemize}
        \item $\sum_{k = 1}^m \frac{q_k d_k}{d_k + 1} = n$
        \item $\sum_{k : \frac{\partial \phi_k}{\partial x_i} \in V} \frac{q_k}{d_k + 1} \dim (L_k \cap V) \leq \dim V$ for any linear subspace $V \subseteq \mathbb{R}^n$.
    \end{itemize}
Assume further that each map $(x, y) \mapsto \phi_k(x, y') - y_n$ (where $y = (y', y_n) \in \mathbb{R}^{n - 1} \times \mathbb{R})$ satisfies the curvature condition $\mathcal{C}$ at $(x^*, \gamma_k(x^*, t_k^*)).$
If  $\eta_k$ is supported in a sufficiently small neighbourhood of $(x^*, \gamma_k(x^*, t_k^*))$, then the set of $m$-tuples $(p_1, \ldots, p_m)$ such that 
$$\int \prod_{k = 1}^m |T_k f_k(x)|^{q_k} dx \lesssim \prod_{k = 1}^m ||f_k||_{p_k}^{q_k}$$ contains $(\frac{d_1 + 1}{d_1}, \ldots, \frac{d_m + 1}{d_m})$ in its closure. 
\end{theorem}

We first show why this implies the result claimed in Theorem \ref{smoothTheorem}.

\begin{proof}[Proof of Theorem \ref{smoothTheorem} assuming Theorem \ref{smoothTheorem2}]
Let $\pi_1, \ldots, \pi_m$ be smooth maps as in Theorem \ref{smoothTheorem}. Then, possibly after a change of variables, we can find maps $\phi_1, \ldots, \phi_m$ such that for each $x$ the map $t \mapsto (t, \phi_k(x, t)) = : \gamma_k(x, t)$ locally parametrizes the hypersurface $\prescript{x}{} \Sigma_k$.

Any $y \in \mathbb{R}^n$ can be written as $y = (y', y_n)$, where $y' = (y_1, \ldots, y_{n - 1}) \in \mathbb{R}^{n - 1}$ and $y_n \in \mathbb{R}$. Let $\pi'_k(x, y) := \phi_k(x, y') - y_n$.
Proposition \ref{invarianceProposition} implies that we may replace the maps $\pi_k$ by the maps $\pi'_k$ and they will satisfy the same conditions. Moreover, the matrix $A_k$ associated with each $\pi'_k$ is given by
    $$\begin{pmatrix}
    0 & \frac{\partial \phi_k}{\partial t_j} & -1 \\
    \frac{\partial \phi_k}{\partial x_i} &  \frac{\partial^2 \phi_k}{\partial x_i \partial t_j} &  0 
    \end{pmatrix}$$ 
It is easy to see that the conditions imposed on these matrices in Theorem \ref{localTheorem} are equivalent to the conditions in Theorem \ref{smoothTheorem2}. Hence, we can apply Theorem \ref{smoothTheorem2} to obtain the desired conclusion.
\end{proof}

To prove Theorem \ref{smoothTheorem2} we first recall the Littlewood-Paley decomposition used in \cite{Gre23}. Let $\phi$ be a non-negative smooth radial function. Assume also that $\phi$ is radially non-increasing, supported inside $B(0, 1/2)$, and has integral $1$. Define $\psi(x) := \phi(x) - 2^{-n} \phi(x/2)$ and $\psi_j(x) = 2^{jn}\psi(2^j x)$ for $j \geq 0$.  Let $R_jf$ for $j \geq 0$ be defined as in \cite{Gre23}, namely

\begin{equation*}
        R_jf := 
        \begin{cases}
            \psi_j * f, \text{ if $j \geq 1$} \\
            \phi * f, \text{ if $j = 0$}
        \end{cases}
    \end{equation*}

We record below an inequality from the proof of Proposition 14 in \cite{Gre23}.
\begin{proposition} \label{RadonApproximation}
    Let $\gamma_t(x), \tilde{\gamma}_t(x) : \mathbb{R}^n \times \mathbb{R}^{n - 1} \to \mathbb{R}^n$ be smooth maps and let $\eta \in C_0^\infty(\mathbb{R}^n \times \mathbb{R}^n)$ be a non-negative function such that $\eta(x, \gamma_t(x))$ is compactly supported.
    Define $$Tf(x) := \int f(\gamma_t(x)) \eta(x, \gamma_t(x)) dt$$
    $$\tilde{T}f(x) := \int f(\tilde{\gamma}_t(x)) \eta(x, \gamma_t(x)) dt.$$ If $$|\gamma_t(x) - \tilde{\gamma}_t(x)| \leq 2^{-j}$$ for all $(x, t)$ in the support of $\eta(x, \gamma_t(x))$, then 
    $$|TR_jf(x) - \tilde{T}R_jf(x)| \lesssim \tilde{T}(|f| * \Psi_j)(x),$$ where $\Psi_j(x) = 2^{j n}\mathbbm{1}_{B_1(0)}(2^{j - 1} x)$.
\end{proposition}

The main idea of the proof of Theorem \ref{smoothTheorem} is to approximate an arbitrary Radon-like transform by the ones that were considered in Section \ref{polynomialSection} and then apply the previous proposition together with Theorem \ref{localTheorem}. The main result on polynomial approximation that we will use is the following theorem of Bagby, Bos and Levenberg 
\cite{Bag02}.

\begin{theorem} \label{JacksonTheorem}
    Let $\phi \in C^D(B(0, 1))$. Then for any $l$ there exists a polynomial $p_l$ of degree at most $l$ such that for any multiindex $\alpha$ with $|\alpha| \leq \min \{l, D\}$ we have 
    $$\sup_{x \in B(0, 1)}|\partial^{\alpha}\phi(x) - \partial^\alpha p_l(x)| \leq \frac{C}{l^{D - |\alpha|}} ||\phi||_{C^D}$$
\end{theorem}

We can now prove the main result of this section.

\begin{proof}[Proof of Theorem \ref{smoothTheorem2}]
    Assume that we are given Radon-like operators $T_k$ with associated smooth $\gamma_k, \phi_k, \eta_k$ and that they satisfy the assumptions of Theorem \ref{smoothTheorem2}. Without loss of generality we can assume that $x^* = t_1^* = \ldots = t_m^* = \phi_1(0, 0) = \ldots = \phi_m(0, 0) = 0$. We will work in a small ball of radius $r_0 > 0$ around the origin.
    
    Next, fix arbitrary $\varepsilon > 0$. By choosing $D$ to be sufficiently large, Theorem \ref{JacksonTheorem} implies that for any $1 \leq k \leq m$ and any $j \geq 0$ we can find a polynomial $p_{kj}$ such that
    
\begin{itemize}
    \item $||p_{kj} - \phi_k||_{C^2} \leq 2^{-j}$,
    \item $\deg p_{kj} \lesssim_{\varepsilon} 2^{\varepsilon j}$ with the implicit constant independent of $j$,
\end{itemize}

Closely approximating the functions $\phi_k$ in the $C^2$ norm allows us to control the "curvature" of these hypersurfaces. This is summarized in the following proposition.

\begin{proposition}
    Define $\pi_{kj}(x, y) = p_{kj}(x, y') - y_n$ where $y = (y', y_n) \in \mathbb{R}^{n - 1} \times \mathbb{R}$. If $r_0$ was chosen sufficiently small, then for sufficiently large $j_1, \ldots, j_m$ we have $$ |\det W| \leq C \prod_{k = 1}^m \left(\frac{Q_{kj_k, E}(y_k, W)}{\Omega_{kj_k, E}(y_k, W)}\right)^\frac{q_k}{d_k + 1} \text{ whenever } x, y_1, \ldots, y_m \in B_{r_0}$$ for some continuous choice of $E = E_{kj_k, y_k} \subseteq T\prescript{x}{}\Sigma_{kj_k}$.
\end{proposition}
\begin{proof}
    Just like in the proof of Theorem \ref{localTheorem}, we know that at $x = t_1 = \ldots = t_m = 0$ for each $k$ there exists a linear subspace $H_k$ of dimension $d_k - 1$ such that $L_k = \text{span } \frac{\partial \phi_k}{\partial x_i} + \frac{\partial^2 \phi_k}{\partial x_i \partial t_j}(H_k)$. Consequently at the origin the desired inequality is satisfied for the original maps $\phi_k$. 
    
    If $j_k$ is sufficiently large and $x, t_1, \ldots, t_m$ are sufficiently close to the origin, then the vector $\nabla_x p_{kj_k}(x, t_k)$ is close to the vector $\nabla_x \phi_k(0, 0)$ and the matrix of second derivatives of $p_{kj_k}$ is close to that of $\phi_k$ at the origin. Then the uniformity over compact sets part of Lemma \ref{BLInequalityLemma} implies that we have the required bound.
\end{proof}
Henceforth, we will assume that the proposition above holds for all $j_1, \ldots, j_m$. This can be achieved by replacing the first few $p_{kj}$ with better approximations.

For each $k$ and $j$ define the associated operator:
$$T_{kj} f(x) := \int f(\gamma_{kj}(x, t)) \eta_k(x, \gamma_k(x, t)) dt,$$ where $\gamma_{kj} (x, t) := (t, p_{kj}(x, t))$.  Notice that we may write $\eta_k(x, \gamma_k(x, t)) = \tilde{\eta}_k(x, \gamma_{kj}(x, t))$ for $$\tilde{\eta}_k(x, (t, z)) := \eta_k(x, \gamma_k(x, t)) \cdot \chi(z)$$ where $\chi$ is a smooth cutoff function that is identically $1$ on a sufficiently large ball around the origin. Therefore, this operator is of the form considered above and we will be able to apply (the proof of) Theorem \ref{localTheorem} to it. 

Next, we can write the exponents $q_k = \frac{l_k}{M}$ as quotients of positive integers. Let $N = l_1 + \ldots + l_m$. Let $(i_1, \ldots, i_{N})$ be such that for any $k$ we have $\# \{s \mid i_s = k\} = l_k$. Define the simplex $\Delta \subseteq \mathbb{R}^{N}$ to be $$\Delta :=  \text{conv}\{e_1, \ldots, e_{N}, (\frac{d_{i_1}}{d_{i_1} + 1}, \ldots, \frac{d_{i_{N}}}{d_{i_{N}} + 1})\}$$ where $e_1, \ldots, e_{N}$ are the standard basis vectors in $\mathbb{R}^{N}$. We will in fact prove the following bound:

$$||\prod_{s = 1}^{N} T_{i_s} g_s||_\frac{1}{M} \lesssim \prod_{s = 1}^{N} ||g_s||_{p_s}$$ 
whenever $(\frac{1}{p_1}, \ldots,  \frac{1}{p_{N}}) \in \text{Int}(\Delta)$.

It implies the theorem by taking $g_s = f_{i_s}$.

To this end, assume we are given functions $g_1, \ldots, g_{N} \geq 0$. For each $s$ we can bound $T_{i_s} g_s$ by 
$$T_{i_s} g_s \lesssim \sum_{j = 0}^\infty |T_{i_s} R_j g_s|$$ and, hence, 
$$ \prod_{s = 1}^{N} T_{i_s} g_s \lesssim \sum_{j_1, \ldots, j_{N} \geq 0} \prod_{s = 1}^{N} |T_{i_s} R_{j_s} g_s|$$

Next, we need to obtain a bound on each summand. For each $k$, set $t_k$ equal to $t_k := \max \{j_s \mid i_s = k\}$. Then by Proposition \ref{RadonApproximation} for each $N$-tuple $(j_1, \ldots, j_N)$ we have that 
$$\prod_{s = 1}^{N}  |T_{i_s} R_{j_s} g_s| \lesssim \prod_{s = 1}^{N} (|T_{i_s t_{i_s}} R_{j_s}g_s| + |T_{i_s t_{i_s}} (g_s * \Psi_{j_s})|).$$

Note that 
\begin{itemize}
    \item $||R_j g||_p \lesssim ||g||_p$ for any $1 \leq p \leq \infty$ and any $j \geq 0$
    \item $||\Psi_j * g||_p \lesssim ||g||_p$ for any $1 \leq p \leq \infty$ and any $j \geq 0$
\end{itemize}

Thus, combining the last bound with the same ideas as in the proof of Theorem \ref{localTheorem}, namely, Lemma \ref{integralBoundLemma} and Gressman's criterion we see that 
$$||\prod_{s = 1}^{N} T_{i_s} R_{j_s} g_s||_{\frac{1}{M}} \leq C(j_1, \ldots, j_{N})\prod_{s = 1}^{N} ||g_s||_{\frac{d_{i_s} + 1}{d_{i_s}}}$$

The constant $C(j_1, \ldots, j_{N})$ in this inequality is bounded by $C'_\varepsilon \cdot (\prod_{i = 1}^m \deg p_{i t_i})^K \lesssim C'_\varepsilon 2^{K \varepsilon (\sum_i t_i)} \leq C'_\varepsilon 2^{K \varepsilon (\sum_s j_s)}$ where the constant $C'_\varepsilon$ is independent of $j_1, \ldots, j_{N}$ and $K$ is independent of  $j_1, \ldots, j_{N}, \varepsilon$.

On the other hand, we also have the following bound.

\begin{proposition}
    For $p_1, \ldots, p_{N} > 1$ satisfying $\frac{1}{p_1} + \ldots + \frac{1}{p_{N}} = 1$ there exists $\chi = \chi(p_1, \ldots, p_{N}) > 0$ such that
    $$||\prod_{s = 1}^{N} T_{i_s} R_{j_s}g_s||_\frac{1}{M} \lesssim 2^{-\chi(\sum_s j_s)}\prod_{s = 1}^{N} ||g_s||_{p_s} $$
\end{proposition}

\begin{proof}
    First, if $r_0$ was sufficiently small, then for some $\varepsilon_0 > 0$ we have the decay of the $L^2$-norm of the operators $T_k R_j$ of the following form: $$||T_k R_jf||_2 \lesssim 2^{-\varepsilon_0 j} ||f||_2.$$ This is proven in Propositions 15 and 13 of \cite{Gre23}.
    Interpolating it with the following bounds from \cite{Gre23}, Proposition 12:
    \begin{itemize}
        \item $||T_k R_j f||_1 \lesssim ||R_j f||_1 \lesssim ||f||_1$
        \item $||T_k R_j f||_\infty \lesssim ||R_j f||_\infty \lesssim ||f||_\infty$
    \end{itemize}
    we get that as long as $p_s \in (1, \infty)$ we have the estimate
    $$||T_{i_s} R_j f||_{p_s} \lesssim 2^{-\theta_s j} ||f||_{p_s}$$ for some $\theta_s > 0$. 
    Using the assumption $\frac{1}{p_1} + \ldots + \frac{1}{p_{N}} = 1$ we may apply Hölder's inequality that yields
    $$||\prod_{s = 1}^{N} T_{i_s} R_{j_s}g_s||_\frac{1}{M} \lesssim ||\prod_{s = 1}^{N} T_{i_s} R_{j_s}g_s||_1 \lesssim \prod_{s = 1}^{N} ||T_{i_s}R_{j_s}g_s||_{p_s} \lesssim 2^{-\chi(\sum_s j_s)}\prod_{s = 1}^{N} ||g_s||_{p_s} $$ with $\chi = \min\{\theta_1, \ldots, \theta_{N}\}$.
\end{proof}
Now consider any $(\frac{1}{p_1}, \ldots, \frac{1}{p_{N}})$ in the (relative) interior of $\Delta$. We may write $$(\frac{1}{p_1}, \ldots, \frac{1}{p_{N}}) = \lambda u + (1 - \lambda)(\frac{d_{i_1}}{d_{i_1} + 1}, \ldots, \frac{d_{i_{N}}}{d_{i_{N}} + 1}),$$ where $u$ belongs to the (relative) interior of $\text{conv}\{e_1, \ldots, e_{N}\}$ and $\lambda > 0$. By multilinear interpolation (see, for example, \cite[Theorem~3.2]{Gra14}) we obtain the bound
$$||\prod_{s = 1}^{N} T_{i_s} R_{j_s}g_s||_\frac{1}{M} \lesssim_\varepsilon 2^{(-\lambda \chi + (1 - \lambda) K \varepsilon)\sum_s j_s} \prod_{s = 1}^{N} ||g_s||_{p_s}$$ where $\chi > 0$ depends only on the point $(p_1, \ldots, p_{N})$. Therefore, if $\varepsilon > 0$ was chosen to be sufficiently small, the expression $-\lambda \chi + (1 - \lambda) K\varepsilon$ is negative.

The desired result now follows by combining the previous steps:
\begin{multline*}
    ||\prod_{s = 1}^{N} T_{i_s} g_s||_\frac{1}{M} \lesssim \left( \sum_{j_1, \ldots, j_{N} \geq 0} || \prod_{s = 1}^{N} T_{i_s} R_{j_s} g_s||_\frac{1}{M}^\frac{1}{M} \right)^M \lesssim  \\ \lesssim \left( \sum_{j_1, \ldots, j_{N} \geq 0}  2^{\frac{(-\lambda \chi + (1 - \lambda) K \varepsilon)\sum_s j_s}{M}}\right)^M \prod_{s = 1}^{N}||g_s||_{p_s}  \lesssim \prod_{s = 1}^{N}||g_s||_{p_s}.
\end{multline*}
\end{proof}

\section{Acknowledgements}
The author would like to thank Philip T. Gressman for his guidance and many helpful discussions.

\end{document}